\documentclass[11pt]{article}
\usepackage{epic,latexsym,amssymb,xcolor}
\usepackage{color}
\usepackage{tikz}
\usetikzlibrary{shapes.geometric}
\usepackage{amsfonts,epsf,amsmath,leftidx}
\usepackage{hyperref}   
\usepackage{geometry}
\usepackage{authblk} 
\usepackage{float}

\usepackage{pgfplots}
\usepackage{mathrsfs}
\usetikzlibrary{arrows}
\usepackage{pdflscape}\usepackage{amsmath, amssymb, amsthm}
\usepackage[linesnumbered,ruled,vlined]{algorithm2e}
\usepackage{geometry}
\usepackage{hyperref}

\usepackage[skip=2pt]{caption}
\newtheorem{thm}{Theorem}

\newtheorem{cor}{Corollary}

\newtheorem{prop}{Proposition}

\usepackage{amsthm}

\usepackage{pgfplots}
\pgfplotsset{compat=1.18}

\usepackage{amsthm}
\usepackage[linesnumbered,ruled,vlined]{algorithm2e}

\let\oldenumerate\enumerate
\renewcommand{\enumerate}{
  \oldenumerate
  \setlength{\itemsep}{0pt}
  \setlength{\parskip}{0pt}
  \setlength{\parsep}{0pt}
}

\begin{document}

\title{Domination and 2-factored domination numbers of a graph}

\author[1,3]{Pawaton Kaemawichanurat}
\author[1,3]{Moe Moe Oo}
\author[2]{Thap Panitanarak\thanks{Corresponding author.}}

\affil[1]{Department of Mathematics, Faculty of Science, King Mongkut's University of Technology Thonburi, Bangkok, Thailand}

\affil[2]{Department of Mathematics and Computer Science, Faculty of Science, Chulalongkorn University, Bangkok, Thailand}

\affil[3]{Mathematics and Statistics with Applications (MaSA)}
\affil[ ]{pawaton.kae@kmutt.ac.th, moe.oo01@kmutt.ac.th, thap.p@chula.ac.th,}

\date{}
\maketitle

\begin{abstract}
A \emph{$2$-factored dominating set} (\emph{$2$fd-set}) of a graph $G$ is a dominating set $F\subseteq V(G)$ whose induced subgraph $G[F]$ contains a spanning subgraph in which every vertex has degree $2$, i.e., a $2$-factor. The minimum cardinality of a $2$fd-set is called the \emph{$2$-factored domination number} and is denoted by $\gamma_{2f}(G)$.

In this paper, we study the relationship between the domination number $\gamma(G)$ and the $2$-factored domination number $\gamma_{2f}(G)$. We prove that $\gamma(G)\leq \gamma_{2f}(G)\leq 3\gamma(G)$ for every claw-free graph in which every vertex belongs to a triangle. Moreover, we show that these bounds are sharp by constructing claw-free graphs that attain every possible integer value between the two bounds. For graphs containing a claw as an induced subgraph, we construct a family of graphs whose ratio $\gamma_{2f}(G)/\gamma(G)$ can be arbitrarily large.
\end{abstract}


\section{Motivation}

Let $G$ be a graph. A set $D\subseteq V(G)$ is called a \emph{dominating set} if every vertex of $G$ is either in $D$ or adjacent to a vertex in $D$. The minimum cardinality of a dominating set is called the \emph{domination number} of $G$ and is denoted by $\gamma(G)$. Domination is a well-known topic in graph theory, and many results have been developed on its properties and bounds (see, for example, \cite{CoH}).

There are several ways to add conditions to a dominating set. For example, one may require the induced subgraph on the dominating set to have certain properties. This leads to other domination parameters, such as $n$-domination, independent domination, paired domination, and total domination; see \cite{FJ,DH,DHMS,CDHLR}. These variations show that the structure of a dominating set can be important, not only its cardinality.

In this paper, we consider a dominating set whose induced subgraph contains a $2$-factor. Recall that a $2$-factor is a spanning subgraph in which every vertex has degree $2$. Equivalently, it is a collection of vertex-disjoint cycles covering all vertices of the graph. We call such a dominating set a \emph{$2$-factored dominating set}, or a \emph{$2$fd-set}. The minimum cardinality of a $2$fd-set is denoted by $\gamma_{2f}(G)$. Since every $2$fd-set is also a dominating set, we have
\[
\gamma(G)\leq \gamma_{2f}(G)
\]
whenever a $2$fd-set exists.

The existence of $2$-factors has been studied extensively. Classical results include the work of Petersen and Tutte on factors of graphs \cite{Petersen,TW}. There are also results on $2$-factors in claw-free graphs; see \cite{FFFL}. A graph is called \emph{claw-free} if it contains no induced subgraph isomorphic to $K_{1,3}$. This class of graphs has received considerable attention, and several structural properties and characterizations are known; see the survey by Faudree, Flandrin, and Ryjáček \cite{FFR}, as well as \cite{CS,RZ}. These results provide a useful setting for studying domination together with cycle structures.

Our interest in $2$-factored domination comes from the relationship between domination and $2$-factors. In our previous work, we studied $2$-factored domination in claw-free cubic graphs \cite{OCPK}. We also considered the enumeration of $2$-factored dominating sets in fixed-width grid graphs \cite{OKSK}. These works motivate us to study the parameter further and to understand how it relates to the ordinary domination number.

The first part of this paper focuses on claw-free graphs. We establish an upper bound for $\gamma_{2f}(G)$ in terms of $\gamma(G)$ and show that the bound is sharp. In the second part, we consider graphs containing a claw as an induced subgraph. We construct a family of such graphs for which the ratio $\gamma_{2f}(G)/\gamma(G)$ can be arbitrarily large. This shows that the relationship between the two domination parameters depends strongly on the structure of the graph.

\section{Domination and $2$-factored domination numbers in a claw-free graph}
In \cite{OCPK}, we showed that there exists a claw-free graph with minimum degree two that does not contain a $2fd$-set. Thus, we may assume that our claw-free graphs throughout this paper have minimum degree at least three. The next lemma is our key result, establishing the upper bound of $\gamma_{2f}(G)$ in terms of $\gamma(G)$. Note that, the following set $S$ does not require a dominating property. It is worth noting that a cycle of length $3$ is called a \textit{triangle}.
\vskip 5 pt

\begin{thm}\label{thm1}
Let $G$ be a claw-free graph and let $S \subseteq V(G)$. If every vertex in $N[S]$ is in a triangle, then there exists a family $\mathcal{C}$ of vertex disjoint cycles such that: 
\begin{enumerate}
    \item $\sum_{C \in \mathcal{C}}|V(C)| \leq 3|S|$ and
    \item $\cup_{C \in \mathcal{C}}V(C) \succ N[w]$ for all $w \in S$.
\end{enumerate}
\end{thm}
\begin{proof}
We prove by induction on the number of vertices of the set $S$. We may assume that $S = \{x\}$ for the base case. By the assumption, $x$ is in a triangle. We may let $G[N(x)]$ contains an edge $yz$ for some $y, z \in N(x)$. We let $\mathcal{C} = \{xyzx\}$. Thus, we have $\sum_{C \in \mathcal{C}}|V(C)|  = 3 = 3|S|$, satisfying (a). Further, because $x \in \cup_{C \in \mathcal{C}}V(C)$ and $\{x\} \succ N[x]$, it follows that $\cup_{C \in \mathcal{C}}V(C) \succ N[x]$, satisfying (b). This proves the basis step.
\vskip 5 pt

\indent Then, we may assume that, for every vertex subset $S'$ such that $|S'| = k - 1$, there exists a family $\mathcal{C}'$ of vertex disjoint cycles such that:\\
\indent (a$^\prime$) $\sum_{C' \in \mathcal{C}'}|V(C')| \leq 3(k - 1))$ and\\
\indent (b$^\prime$) $\cup_{C' \in \mathcal{C}'}V(C') \succ N[x']$ for all $x' \in S'$.
\vskip 5 pt

\indent We let $S$ be a vertex subset of $G$ such that $|S| = k$. Let $x \in S$ and $S' = S \setminus \{x\}$. By the inductive hypothesis, there exists a family $\mathcal{C}'$ of vertex disjoint cycles satisfying Properties (a$^\prime$) and (b$^\prime$). If $x \in V(C')$ for some $C' \in \mathcal{C}'$, then we let $\mathcal{C} = \mathcal{C}'$. By (a$^\prime$), we have that $\sum_{C \in \mathcal{C}}|V(C)| \leq 3(k - 1) < 3|S|$, satisfying (a). Further, because $x \in \cup_{C \in \mathcal{C}}V(C)$ and $\{x\} \succ N[x]$, it follows that $\cup_{C \in \mathcal{C}}V(C) \succ N[x]$. This together with (b$^\prime$) implies (b).
\vskip 5 pt

\indent Thus, we may assume that $x \notin V(C')$ for any $C' \in \mathcal{C}'$. Since $x$ is in a triangle, we can let $zy$ be an edge of $G[N(x)]$. If $y, z \notin \cup_{C' \in \mathcal{C}'}V(C')$, then we let $\mathcal{C} = \mathcal{C}' \cup \{xyzx\}$. By (a$^\prime$) and (b$^\prime$), we have that 
\begin{align*}
  \sum_{C \in \mathcal{C}}|V(C)| = (\sum_{C' \in \mathcal{C}'}|V(C')|) + |\{x, y, z\}| \leq 3(k - 1) + 3 = 3k,
\end{align*} 
satisfying (a), and
\begin{align*}
  \cup_{C \in \mathcal{C}}V(C) = (\cup_{C' \in \mathcal{C}'}V(C')) \cup \{x, y, z\} \succ N[w] 
\end{align*}
for all $w \in S$ which proves (b).

\indent Thus, we may assume that every edge of $G[N(x)]$ has at least one end vertex in $\cup_{C' \in \mathcal{C}'}V(C')$. Hence, we may let $y_{1}z_{1}, ..., y_{l}z_{l}$ be all the edges of $G[N(x)]$ such that $\{y_{1}, ..., y_{l}\} \subseteq \cup_{C' \in \mathcal{C}'}V(C')$. If $x$ contains no isolated vertex, then $N(x) = \{y_{1}, ..., y_{l}, z_{1}, ..., z_{l}\}$. In this case, we have that $\{y_{1}, ..., y_{l}\} \succ N[x]$. Because $\{y_{1}, ..., y_{l}\} \subseteq \cup_{C' \in \mathcal{C}'}V(C')$, it follows that $\cup_{C' \in \mathcal{C}'}V(C') \succ N[x]$. We let $\mathcal{C} = \mathcal{C}'$. Thus, by (a$^\prime$), we have that
\begin{align*}
  \sum_{C \in \mathcal{C}}|V(C)| = \sum_{C' \in \mathcal{C}'}|V(C')| \leq 3(k - 1) < 3|S|,
\end{align*} 
satisfying (a). Further, by (b$^\prime$), we have that 
\begin{align*}
  \cup_{C \in \mathcal{C}}V(C) = \cup_{C' \in \mathcal{C}'}V(C') \succ N[w] 
\end{align*}
for all $w \in S$ which proves (b).
\vskip 5 pt

\indent Hence, we may assume that $G[N(x)]$ has an isolated vertex $u$. Because of the claw freeness, $u$ is the only isolated vertex of $G[N(x)]$. Namely, $N(x) = \{u, y_{1}, ..., y_{l}, z_{1}, ..., z_{l}\}$. If $u \in \cup_{C' \in \mathcal{C}'}V(C')$, then we let $\mathcal{C} = \mathcal{C}'$. Thus, by (a$^\prime$), we have that
\begin{align*}
  \sum_{C \in \mathcal{C}}|V(C)| = \sum_{C' \in \mathcal{C}'}|V(C')| \leq 3(k - 1) < 3|S|,
\end{align*} 
satisfying (a). Further, by (b$^\prime$), we have that 
\begin{align*}
  \cup_{C \in \mathcal{C}}V(C) = \cup_{C' \in \mathcal{C}'}V(C') \succ N[w] 
\end{align*}
for all $w \in S$ which proves (b).
\vskip 5 pt

\indent We assume that $u \notin \cup_{C' \in \mathcal{C}'}V(C')$. We let $N'(u) = N(u) \setminus \{x\}$. If $N'(u) \cap \cup_{C' \in \mathcal{C}'}V(C') \neq \emptyset$, then $\cup_{C' \in \mathcal{C}'}V(C') \succ N[x]$. We let $\mathcal{C} = \mathcal{C}'$. Thus, by (a$^\prime$), we have that
\begin{align*}
  \sum_{C \in \mathcal{C}}|V(C)| = \sum_{C' \in \mathcal{C}'}|V(C')| \leq 3(k - 1) < 3|S|,
\end{align*} 
satisfying (a). Further, by (b$^\prime$), we have that 
\begin{align*}
  \cup_{C \in \mathcal{C}}V(C) = \cup_{C' \in \mathcal{C}'}V(C') \succ N[w] 
\end{align*}
for all $w \in S$ which proves (b). Hence, we assume that $N'(u) \cap \cup_{C' \in \mathcal{C}'}V(C') = \emptyset$. Because $ux \in E(G)$ and $x \in S$, it follows that $u \in N[S]$. By the assumption, $u$ is in a triangle. We can let $c, d \in N'(u)$ such that $cd$ is an edge of $G[N'(u)]$. Then, we let $\mathcal{C} = \mathcal{C}' \cup \{ucdu\}$. Thus, by (a$^\prime$), we have that
\begin{align*}
  \sum_{C \in \mathcal{C}}|V(C)| = \sum_{C' \in \mathcal{C}'}|V(C')| + |\{c, d, u\}| \leq 3(k - 1) + 3 = 3|S|,
\end{align*} 
satisfying (a). Further, by (b$^\prime$), we have that 
\begin{align*}
  \cup_{C \in \mathcal{C}}V(C) = (\cup_{C' \in \mathcal{C}'}V(C')) \cup \{c, d, u\} \succ N[w] 
\end{align*}
for all $w \in S$ which proves (b). This completes the proof of the theorem.    
\end{proof}
\vskip 5 pt

\indent The condition ``every vertex in the set $N[S]$ is in a triangle" cannot be removed. For $k \geq 1$, w let $C_{3k + 1}$ be a cycle of length $3k+1$ with the vertices $x_{1}, ..., x_{3k + 1}$. The graph $C_{3k + 1}$ is claw-free but no vertex is in a triangle. Let $S = \{x_{1}, ..., x_{k}\}$. The only cycle of this graph is $C_{3k + 1}$ itself. Hence, to dominate all the close neighbors of vertices of $S$, we have $\mathcal{C} = \{C_{3k + 1}\}$. But $\sum_{C \in \mathcal{C}}|V(C_{3k + 1})| = 3k + 1 > 3k = |S|$, violating (a). 
\vskip 5 pt

\indent It is easy to see that every vertex in the set $N[S]$ is in a triangle if the graph $G$ has minimum degree at least 3. Thus, by Theorem \ref{thm1}, we obtain the following corollary.
\vskip 5 pt

\begin{cor}\label{cor1}
Let $G$ be a claw-free graph and let $S \subseteq V(G)$. Then $G$ has a family $\mathcal{C}$ satisfying the properties $(a)$ and $(b)$ in Theorem \ref{thm1} if $\delta(G) \geq 3$.
\end{cor}
\vskip 5 pt

\indent The claw-freeness of $G$ in Corollary \ref{cor1} cannot be removed although $\delta(G) \geq 3$. For $l \geq 2$, we let $D_{5l + 1}$ be the graph obtained from two copies of cycle of length $5l + 1$, $C_{5l + 1} = x_{1}x_{2}...x_{5l + 1}x_{1}$ and $C'_{5l + 1} = y_{1}y_{2}...y_{5l + 1}y_{1}$ by joining $x_{i}$ to $y_{i}$ for all $1 \leq i \leq 5l + 1$. The graph $D_{5l + 1}$ contains a claw as an induced subgraph and has $\delta(D_{5l + 1}) \geq 3$. Let $S = \{x_{1}, x_{6}, ..., x_{5l - 4}\}$. Thus $|S| = l$. Let $\mathcal{C}$ be the family of vertex disjoint cycles such that $\cup_{C \in \mathcal{C}}\cup(C) \succ N[x_{i}]$ for all $i \in \{1, 6, 11, ..., 5l - 4\}$. Let $X_{i} = \{x_{i - j}, y_{i - j} : \text{ for all }-2 \leq j \leq 2\}$ where the indices are taken modulo $5l + 1$. It can be checked that $|(\cup_{C \in \mathcal{C}}V(C)) \cap X_{i}| \geq 4$ and $X_{i} \cap X_{i'} = \emptyset$ for any pair of distinct $i. i' \in \{1, 6, ..., 5l - 4\}$. Thus, $|\cup_{C \in \mathcal{C}}V(C)| = \sum_{i \in\{1, 6, ..., 5l - 4\}}|(\cup_{C \in \mathcal{C}}V(C)) \cap X_{i}| \geq 4l > l = |S|$, violating (a).
\vskip 5 pt

\indent By Theorem \ref{thm1}, we can establish the following result that are the upper and lower bound of $2$-factored domination number in terms of domination number of claw-free graph.
\vskip 5 pt

\begin{thm}\label{real}
 Let $G$ be a claw-free graph. If every vertex of $G$ is in a triangle, then,
 \begin{align*}
     \gamma(G) \leq \gamma_{2f}(G) \leq 3\gamma(G).
 \end{align*}
The bounds are sharp. In particular, for all natural numbers $k$ and $l$ such that $3 \leq k \leq l \leq 3k$, there exists a claw-free graph $G$ such that $\gamma(G) = k$ and $\gamma_{2f}(G) = l$.
\end{thm}
\begin{proof}
We first let $S$ be a smallest $2$-factored dominating set of $G$. Clearly, $S$ is also a dominating set. By The minimality of $\gamma(G)$, we have that
\begin{align*}
    \gamma(G) \leq |S| = \gamma_{2f}(G),
\end{align*}
establishing the lower bound. For the upper bound, we let $D$ be a smallest dominating set of $G$. By Theorem \ref{thm1} (a), there exists a family $\mathcal{C}$ of vertex disjoint cycles such that $\sum_{C \in \mathcal{C}}|V(C)| \leq 3|D|$. By Theorem \ref{thm1} (b), we have that $\cup_{C \in \mathcal{C}}V(C) \succ N[w]$ for all $w \in D$. Because $D$ is a dominating set, it follows that $\cup_{w \in D}N[w] = V(G)$. Thus, $\cup_{C \in \mathcal{C}}V(C) \succ V(G)$, implying that $\cup_{C \in \mathcal{C}}V(C)$ is a $2$-factored dominating set. By the minimality of $\gamma_{2f}(G)$, we have that
\begin{align*}
    \gamma_{2f}(G) \leq \sum_{C \in \mathcal{C}}|V(D)| \leq 3|S| = 3\gamma(G),
\end{align*}
establishing the upper bound. 
\vskip 5 pt

\indent To prove the realizability, we need the following two classes of graphs.
\vskip 5pt 

\noindent \emph{The Graphs $A(t)$}. For an integer $t \geq 2$, we let $K_{t}$ be a clique of $t$ vertices. Moreover, we let $x,y,z$ be vertices. The graph $A(t)$ is obtained from $K_{t}$ and $x,y,z$ by joining $x,y,z$ to every vertex of $K_{t}$ and joining $y$ to $z$. It is worth noting that the graph $A(t)$ is in fact the graph having a vertex joining to $t$ vertices of a clique of $t+2$ vertices. An example of the Graph $A(t)$ is illustrated in Figure \ref{A2}.
\vskip 5 pt

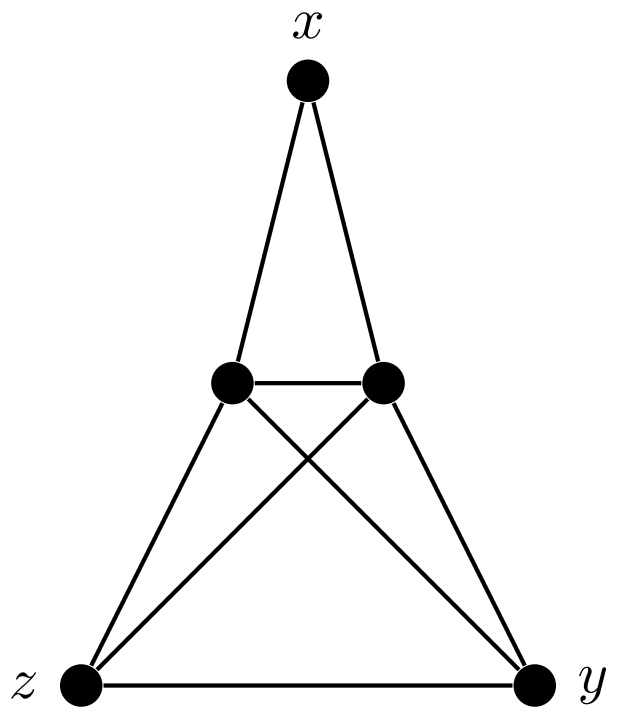
\begin{figure}[htbp]
\centering
\begin{tikzpicture}[
    main_node/.style={
        circle,
        fill=black,
        inner sep=0pt,
        minimum size=8pt
    }
]

\node[main_node] (0) at (2, 5) {};
\node[main_node] (1) at (1, 5) {};
\node[main_node, label=above:$x$] (2) at (1.5, 7) {};
\node[main_node, label=right:$y$] (3) at (3, 3) {};
\node[main_node, label=left:$z$] (4) at (0, 3) {};

\path[draw, thick]
    (1) edge (2)
    (0) edge (2)
    (4) edge (3)
    (3) edge (0)
    (1) edge (0)
    (0) edge (4)
    (3) edge (1)
    (1) edge (4);

\end{tikzpicture}
\vspace{10pt}
\caption{The Graph $A(2)$}
\label{A2}
\end{figure}

\noindent\emph{The Graphs $H(k,p)$.}
Let $k \geq 3$ and $0 \leq p \leq k$ be integers.
If $p < k$, let $Q_1,\dots,Q_{k-p}$ be copies of the complete graph of order $q \geq 3$, and choose a vertex $c_i \in V(Q_i)$ for each $i=1,\dots,k-p$.
If $p=k$, no such copies are included.
Further, let $m_1,m_1',\dots,m_p,m_p'$ be $2p$ vertices, and let $u_i v_i w_i u_i$, for $i=1,\dots,p$, be $p$ triangles.
The graph $H(k,p)$ is constructed from the cliques $Q_1,\dots,Q_{k-p}$, the vertices $m_1,m_1',\dots,m_p,m_p'$, and the triangles $u_1v_1w_1u_1,\dots,u_pv_pw_pu_p$ by:
\begin{itemize}
    \item adding edges so that the set 
    \begin{align*}
        M = (V(Q_1) \setminus \{c_{1}\}) \cup \dots \cup (V(Q_{k-p}) \setminus \{c_{k-p}\}) \cup \{m_1, m_1', \dots, m_p, m_p'\}
    \end{align*}
    forms a clique and
    \item joining the vertices $u_i$ and $v_i$ to $m_i$, and joining the vertex $w_i$ to $m_i'$.
\end{itemize}
The graph $H(k, p)$ has $(k-p)(q+1) + 5p$ vertices. Figure \ref{H} shows $H(3, 1)$ with $q = 2$.
\vskip 15 pt

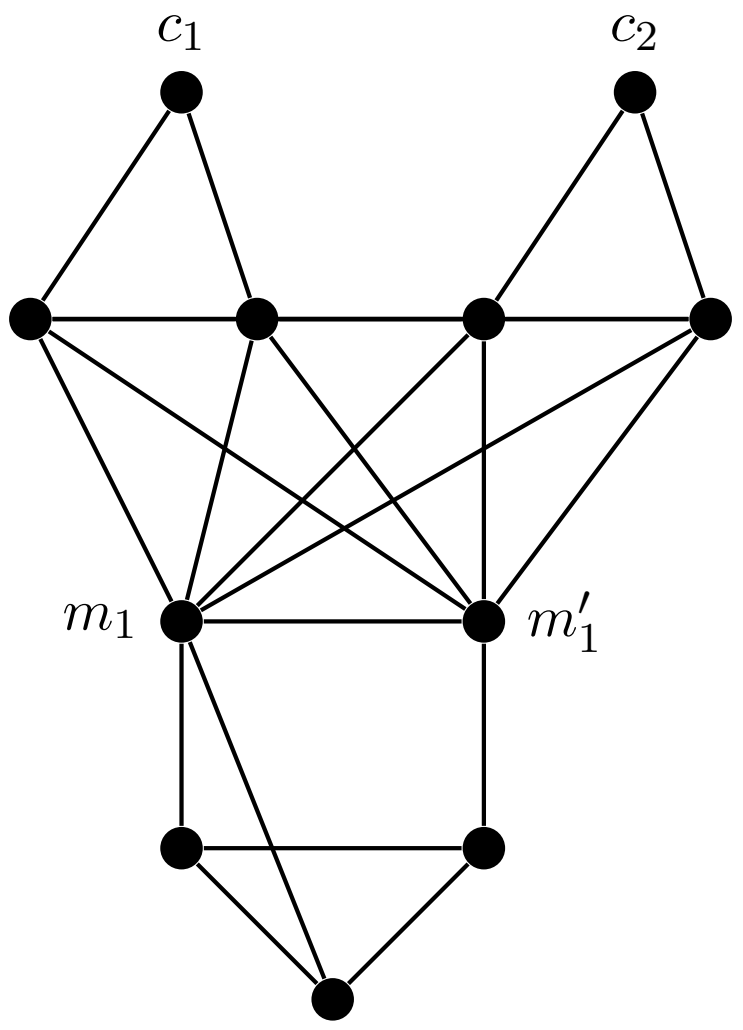
\begin{figure}[htbp]
\centering
\begin{tikzpicture}[
    main_node/.style={
        circle,
        fill=black,
        inner sep=0pt,
        minimum size=8pt
    }
]

\node[main_node, label=above:$c_{1}$] (0) at (-3,5) {};
\node[main_node] (1) at (-4,3.5) {};
\node[main_node] (2) at (-2.5,3.5) {};

\node[main_node, label=above:$c_{2}$] (5) at (0,5) {};
\node[main_node] (3) at (-1,3.5) {};
\node[main_node] (4) at (0.5,3.5) {};

\node[main_node, label=left:$m_{1}$] (6) at (-3,1.5) {};
\node[main_node, label=right:$m'_{1}$] (7) at (-1,1.5) {};

\node[main_node] (8) at (-3,0) {};
\node[main_node] (9) at (-2,-1) {};
\node[main_node] (10) at (-1,0) {};

\path[draw, thick]
(0) edge (1)
(1) edge (2)
(2) edge (0)
(5) edge (3)
(5) edge (4)
(4) edge (3)
(6) edge (8)
(8) edge (9)
(6) edge (9)
(9) edge (10)
(10) edge (8)
(6) edge (7)
(7) edge (10)
(2) edge (3)
(3) edge (1)
(2) edge (4)
(6) edge (1)
(2) edge (6)
(6) edge (3)
(7) edge (4)
(3) edge (7)
(1) edge (4)
(2) edge (7)
(1) edge (7)
(6) edge (4);

\end{tikzpicture}
\vspace{10pt}
\caption{The Graph $H(3, 1)$ with $q = 2$}
\label{H}
\end{figure}

\noindent We let $k,l \in N$ such 
that 
\begin{align}
    3 \leq k \leq l \leq 3k  \label{eq:k-l-condition} 
\end{align}

\noindent Thus we may have $0 \leq r \leq 2k$ such that $l = 3k - r$. Further, we let $A_{1}(t_{1}),..., A_{s}(t_{s})$ be $s$ copies of the graph $A(t)$. For $1 \leq i \leq s$,  we rename $x,y,z$ and $K_{t}$ to $x_{i}, y_{i}, z_{i}$ and $K_{t_{i}}$ of $A_{i}(t_{i})$, respectively.
\vskip 5 pt

\indent We will show that, for all $k,l$ satisfying Equation (\ref{eq:k-l-condition}), there exists a claw-free graph $G(k,l)$ having $\gamma(G(k,l)) = k$ and $\gamma_{2f}(G(k,l)) = l$. We distinguish several cases according to the values $k, l$.
\vskip 5 pt

\noindent \textbf{Case 1:} $l = 3k$\\
\indent In this case, we have $r = 0$. The graph $G(k,3k)$ is obtained  from $k$ copies $A_{1}(t_{1}),..., A_{k}({t_{k}})$ of $A(t)$ by joining the vertex $y_{i}$ of $A_{i}(t_{i})$ to the vertex $z_{i+1}$ of $A_{i+1}(t_{i+1})$ for all $  1 \leq i \leq k-1$ and joining the vertex $y_{k}$ of $A_{k}(t_{k})$ to the vertex $z_{1}$ of $A_{1}(t_{1})$. An example of the graph in this case is illustrated in Figure \ref{Case1}. It can be checked that the graph $G(k, 3k)$ in this case is claw-free.

\vskip 10 pt

\begin{figure}[htbp]
\centering
\begin{tikzpicture}[
    main_node/.style={
        circle,
        fill=black,
        inner sep=0pt,
        minimum size=8pt
    }
]

\node[main_node] (0) at (-2.1, 3.3) {};
\node[main_node] (1) at (-1.3, 3.3) {};
\node[main_node] (2) at (-2.1, 4.1) {};
\node[main_node] (3) at (-1.3, 4.1) {};
\node[main_node] (4) at (-1.7, 4.9) {};

\node[main_node] (5) at (-0.6, 2.6) {};
\node[main_node] (6) at (-0.6, 1.8) {};
\node[main_node] (7) at (0.4, 2.6) {};
\node[main_node] (8) at (0.4, 1.8) {};
\node[main_node] (9) at (1.2, 2.2) {};

\node[main_node] (10) at (-2.8, 2.6) {};
\node[main_node] (11) at (-2.8, 1.8) {};
\node[main_node] (12) at (-3.8, 2.6) {};
\node[main_node] (13) at (-3.8, 1.8) {};
\node[main_node] (14) at (-4.6, 2.2) {};

\node[main_node] (15) at (-2.1, 1.0) {};
\node[main_node] (16) at (-1.3, 1.0) {};
\node[main_node] (17) at (-2.1, 0.2) {};
\node[main_node] (18) at (-1.3, 0.2) {};
\node[main_node] (19) at (-1.7, -0.6) {};

 \path[draw, thick]
(4) edge node {} (2) 
(4) edge node {} (3) 
(2) edge node {} (3) 
(2) edge node {} (0) 
(0) edge node {} (1) 
(1) edge node {} (3) 
(2) edge node {} (1) 
(3) edge node {} (0) 
(7) edge node {} (9) 
(9) edge node {} (8) 
(8) edge node {} (6) 
(6) edge node {} (5) 
(5) edge node {} (7) 
(8) edge node {} (7) 
(5) edge node {} (8) 
(6) edge node {} (7) 
(14) edge node {} (12) 
(14) edge node {} (13) 
(13) edge node {} (11) 
(11) edge node {} (12) 
(12) edge node {} (13) 
(12) edge node {} (10) 
(10) edge node {} (11) 
(13) edge node {} (10) 
(17) edge node {} (19) 
(19) edge node {} (18) 
(18) edge node {} (16) 
(16) edge node {} (15) 
(15) edge node {} (17) 
(17) edge node {} (18) 
(18) edge node {} (15) 
(17) edge node {} (16) 
(16) edge node {} (6) 
(5) edge node {} (1) 
(0) edge node {} (10) 
(11) edge node {} (15) 
;

\end{tikzpicture}
\vspace{10pt}
\caption{The Graph $G(k, 3k)$ when $k = 4$ and $t_{1} = \cdots = t_{4} = 2$.}
\label{Case1}
\end{figure}
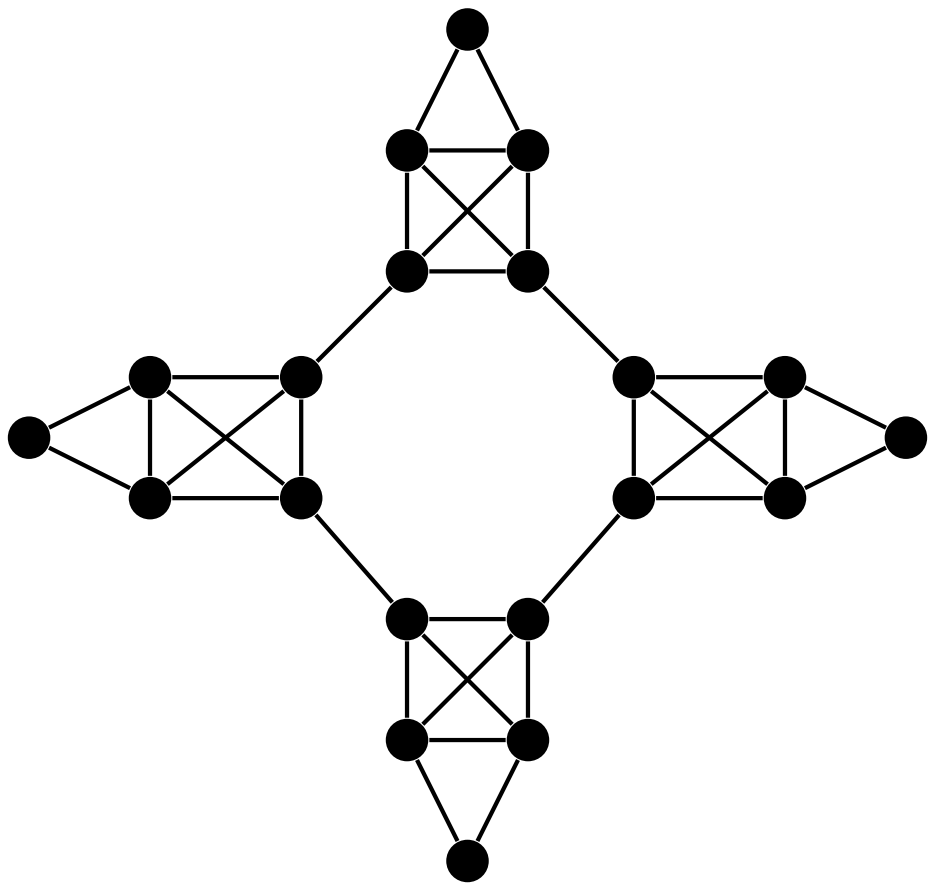

\indent We have that $\{a_{1},...,a_{k}\}$ is a dominating set where $a_{i} \in V(K_{t_{i}})$ for all $1 \leq i \leq k$. By the minimality, 
\begin{align*}
 \gamma(G(k,3k)) \leq |D| = k. 
 \end{align*}
\noindent Conversely, observe that if $D$ is a smallest dominating set, then 
\begin{align*}
\gamma(G(k,2k)) = |D \cap (\{x_{i}\} \cup V(K_{t_{i,1}}))| \geq 1 .    
\end{align*}
 Thus, \begin{align}
 |D| \geq \sum_{i=1}^{k} |D \cap (\{x_{i}\} \cup V(K_{t_{i,1}}))| \geq k.     
 \end{align}
So \[
\gamma(G(k,3k))=k.
\]

For the $2$-factored domination number, we let 
\begin{align*}
 a_{i}, b_{i} \in V(K_{t_{i}}) \textit{ for all }   1 \leq i \leq k.   
\end{align*}

Clearly, $ \cup_{i=1}^{k} \{x_{i}, a_{i}, b_{i}\}$ is a $2$-factored dominating set of $G(k,3k)$. 

\noindent By minimality of $\gamma_{2f}(G(k,3k))$, we have 
\begin{align*}
  \gamma_{2f}(G(k,3k)) \leq |\cup_{i=1}^{k} \{x_{i}, a_{i}, b_{i}\}| = 3k.  
\end{align*}

For the lower bound of $\gamma_{2f}(G(k,3k))$, we let $S$ be a smallest $2$fd-set. It can be checked tht $|S \cap V(A_{i}(t_{i}))| \geq 3$. Thus, 
\begin{align*}
\gamma_{2f}(G(k,3k)) = |S| = \sum_{i=1}^{k} | S \cap V(A_{i}(t_{i}))|| \geq 3k  
\end{align*}
Therefore, $\gamma_{2f}(G(k,3k)) = 3k.$
\vskip 8 pt

\noindent \textbf{Case 2:} $ l = 3k-r$ for $1 \leq r \leq k$.\\
\indent The graph $G(k, 3k -r)$ in this case is obtained from $k$ copies $A_{1}(t_{1}),..., A_{k}(t_{k})$ of $A(t)$ by, 
\begin{itemize}
    \item identifying the vertex $y_{k}$ of $A_{k}(t_{k})$ to the vertex of $z_{1}$ of $A_{1}(t_{1})$, and call this vertex $w_{1}$, and identifying the vertex $y_{i}$ of $A_{i}(t_{i})$ to the vertex $z_{i+1}$ of $A_{i+1}(t_{i+1})$, and call this vertex $w_{i+1}$ for all $ 1 \leq i \leq r - 1$, and 

    \item joining the vertex $y_{j}$ of $A_{j}(t_{j})$ to the vertex $z_{j+1}$ of $A_{j+1}(t_{j+1})$ for all $r \leq j \leq k-1$. (We have this step only when $r \leq k-1$).
\end{itemize}
An example of the graph in this case is illustrated in Figure \ref{Case2}. It can be checked that the graph $G(k, 3k - r)$ is claw-free.
\vskip 5 pt

\vskip 10 pt

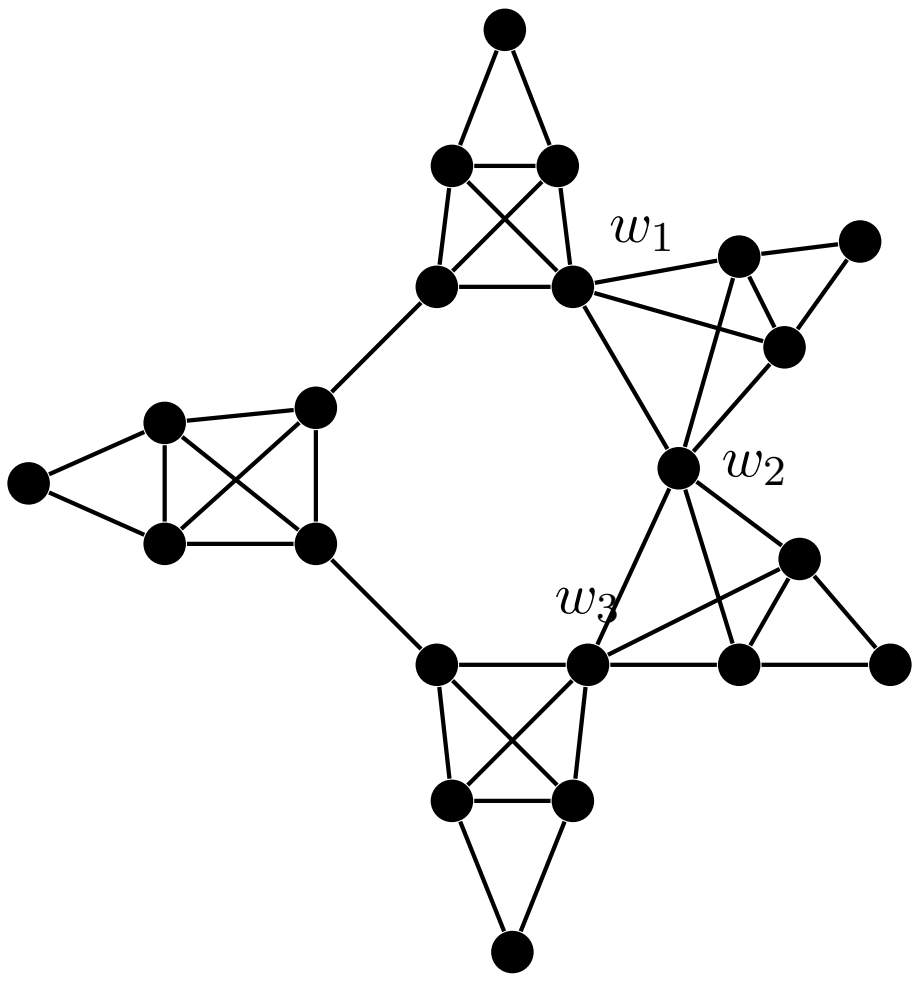
\begin{figure}[htbp]
\centering
\begin{tikzpicture}[
    main_node/.style={
        circle,
        fill=black,
        inner sep=0pt,
        minimum size=8pt
    }
]

\node[main_node] (0)  at (-2.2,  3.1) {};
\node[main_node, label=above right:$w_{1}$] (1)  at (-1.3,  3.1) {};
\node[main_node] (2)  at (-2.1,  3.9) {};
\node[main_node] (3)  at (-1.4,  3.9) {};
\node[main_node] (4)  at (-1.75, 4.8) {};

\node[main_node] (5)  at (-3.0,  2.3) {};
\node[main_node] (6)  at (-3.0,  1.4) {};
\node[main_node] (7)  at (-4.0,  2.2) {};
\node[main_node] (8)  at (-4.0,  1.4) {};
\node[main_node] (9)  at (-4.9,  1.8) {};

\node[main_node] (10) at (-2.2,  0.6) {};
\node[main_node, label=above:$w_{3}$] (11) at (-1.2,  0.6) {};
\node[main_node] (12) at (-2.1, -0.3) {};
\node[main_node] (13) at (-1.3, -0.3) {};
\node[main_node] (14) at (-1.7, -1.3) {};

\node[main_node, label=right:$w_{2}$] (15) at (-0.6,  1.9) {};
\node[main_node] (16) at (-0.2,  3.3) {};
\node[main_node] (17) at ( 0.1,  2.7) {};
\node[main_node] (18) at ( 0.6,  3.4) {};
\node[main_node] (19) at ( 0.2,  1.3) {};
\node[main_node] (20) at (-0.2,  0.6) {};
\node[main_node] (21) at ( 0.8,  0.6) {};

 \path[draw, thick]
(4) edge node {} (2) 
(4) edge node {} (3) 
(2) edge node {} (3) 
(2) edge node {} (0) 
(0) edge node {} (1) 
(1) edge node {} (3) 
(2) edge node {} (1) 
(3) edge node {} (0) 
(9) edge node {} (7) 
(9) edge node {} (8) 
(8) edge node {} (6) 
(6) edge node {} (7) 
(7) edge node {} (8) 
(7) edge node {} (5) 
(5) edge node {} (6) 
(8) edge node {} (5) 
(12) edge node {} (14) 
(14) edge node {} (13) 
(13) edge node {} (11) 
(11) edge node {} (10) 
(10) edge node {} (12) 
(12) edge node {} (13) 
(13) edge node {} (10) 
(12) edge node {} (11) 
(0) edge node {} (5) 
(6) edge node {} (10) 
(21) edge node {} (20) 
(20) edge node {} (19) 
(19) edge node {} (21) 
(18) edge node {} (16) 
(16) edge node {} (17) 
(17) edge node {} (18) 
(1) edge node {} (16) 
(16) edge node {} (15) 
(1) edge node {} (15) 
(15) edge node {} (17) 
(1) edge node {} (17) 
(15) edge node {} (19) 
(19) edge node {} (11) 
(15) edge node {} (20) 
(15) edge node {} (11) 
(11) edge node {} (20) 
;

\end{tikzpicture}
\vspace{10pt}
\caption{The Graph $G(k, 3k - r)$ when $k = 5, r = 3$ and $t_{1} = \cdots = t_{5} = 2$.}
\label{Case2}
\end{figure}

We see that $\{a_{1},..., a_{k}\}$ is a dominating set of $G(k, 3k - r)$ where $a_{i} \in V(K_{t_{i}})$ for $1 \leq i \leq k$. By the minimality of $\gamma(G(k,3k-r))$, we have 
\[
\gamma(G(k,3k-r))
\leq \left|\{x_1,\ldots,x_k\}\right|=k.
\]
\noindent Further, we may let $D$ be a smallest dominating set of $G(k,3k-r)$.  To dominate $x_{i}$, we have $|D \cap (\{x_{i}\} \cup V(K_{t_{i}})| \geq 1$. Thus,
\begin{align*}
\gamma(G(k,3k-r)) = |D| \geq \sum_{i= 1}^{k} |D \cap (\{x_{i}\} \cup V( K_{t_{i}}))| \geq k.
\end{align*}
Therefore, $\gamma(G(k, 3k-r)) = k $.  
\vskip 5 pt

\indent We next show that $\gamma_{2f}(G(k, 3k-r)) = 3k-r$. Let $a_{i} \in V(K_{t_{i}})$ for $ 1 \leq i \leq k$. We see that 
$C = w_{1}a_{1}w_{2}a_{2}...w_{r}a_{r}y_{r}z_{r+1}a_{r+1}y_{r+1}z_{r+2}a_{r+2}y_{r+2}...z_{k}a_{k}w_{1}$ is a cycle of $3k-r$ vertices such that $V(C)$ is a dominating set of $G(k,3k-r)$. By the minimality of $\gamma_{2f}(G(k,3k-r))$, \begin{align*}
\gamma_{2f}(G(k,3k-r)) \leq 3k-r.    
\end{align*} 
Next we let $S$ be a smallest $2$fd-set of $G(k, 3k-r)$. We can see that $|S \cap (V(K_{t_{i}}) \cup \{w_{i+1}\}| \geq 2$ for all $1 \leq i \leq r-1$ and $|S \cap (V(K_{t_{r}}) \cup \{y_{r}\} | \geq 2$.
\vskip 8 pt

\indent Further, $|S \cap V(A(t_{j}))| \geq 3$ for $r+1 \leq j \leq k.$ Thus,
\begin{align*}
\gamma_{2f}(G(k,3k-r))
&= |S| \\
&= \sum_{i=1}^{r-1}
\left|S \cap (V(K_{t_i}) \cup \{w_{i+1}\})\right| + \left|S \cap (V(K_{t_r}) \cup \{y_r\})\right| + \sum_{j=r+1}^{k} \left|S \cap V(A(t_j))\right| \\
&\geq 2(r-1)+2+3(k-r) = 3k-r.
\end{align*} Hence, $\gamma_{2f}(G(k,3k-r)) = 3k - r$.
\vskip 5 pt

\noindent \textbf{Case 3:} $l = 2k - r$ for $1 \leq r \leq k$.\\
\indent In this case, we will show that: for $k \ge 3$, $0 \le p \le k-1$ and $q \ge 2$, the graph $H(k, p)$ is claw-free, $\delta(H(k, p)) \ge 2$, $\gamma(H(k, p)) = k$ and $\gamma_{2f}(H(k, p)) = k + p$. We note in this case that $l = 2k - r$. By setting $2k - r = k + p$, we can let $G(k, 2k - r) = H(k, p)$. 
\vskip 5 pt

\indent For the domination number, we see that $V(Q_i)$ for $1 \le i \le k-p$ and $N_{G(k, 2k - r)}[w_i] = \{u_i, v_i, w_i, m_i'\}$ for $1 \le i \le p$ are pairwise disjoint. Thus if $D$ is a smallest dominating set, we have that
\begin{align*}
    \gamma(G(k, 2k - r)) = |D| \geq \sum^{k-p}_{i = 1}|D \cap V(Q_i)| + \sum^{p}_{i=1}|D \cap \{u_i, v_i, w_i, m_i'\}| \geq (k - p) + p \geq k.
\end{align*}
Conversely, let $d_i \in V(Q_i) \setminus \{c_{i}\}$. The set $\{d_1, \dots, d_{k-p}, u_1, \dots, u_p\}$ dominates $G(k, 2k - r)$. By the minimality of $\gamma(G(k, 2k - r))$, we have that $\gamma(G(k, 2k - r)) \leq k$, implying that $\gamma(G(k, 2k - r)) = k$.
\vskip 5 pt

\indent For the $2$-factored domination number, the set $\{d_1, \dots, d_{k-p}, m_1, m_1', \dots, m_p, m_p'\}$ is a $2$-factored dominating set. By the minimality of $\gamma_{2f}(G(k, 2k - r))$, we have that $\gamma_{2f}(G(k, 2k - r)) \leq k + p$. Conversely, we let $S$ be a smallest $2$-factored dominating set of $G(k, 2k - r)$. For $1 \le i \le k-p$, it can be checked that $|S \cap V(Q_i)| \geq 1$, and for $1 \le i \le p$, we have $|D \cap \{u_i, v_i, w_i, m_i, m_i'\}| \geq 2$. Hence,  
\begin{align*}
 \gamma_{2f}(G(k, 2k - r)) &= |S| \\
 &\geq \sum_{i=1}^{k-p}|S \cap V(Q_i)| + \sum_{i=1}^{p}|D \cap \{u_i, v_i, w_i, m_i, m_i'\}|\\
 &\ge (k-p) + 2p = k + p,   
\end{align*}
implying that $\gamma_{2f}(G(k, 2k - r)) = k + p = 2k - r = l$. This proves Theorem \ref{real}.
\end{proof}
\vskip 5 pt

\indent It is worth noting that the condition every vertex is in a triangle of $G$ can be replaced by the minimum degree at least three by applying Corollary \ref{cor1} to obtain the upper bound. The construction can be also obtained by setting $t_{i} \geq 3$ for all $1 \leq i \leq s$ for the graph $A_{i}(t_{i})$ and, in the graph $H(k, p)$, we set $q \geq 3$ and enlarging all $u_{i'}$ as a clique $U_{i'}$ of order at least two for all $1 \leq i' \leq p$ and joining all vertices of $U_{i'}$ to $v_{i'}, w_{i'}$ and $m_{i'}$.
\vskip 5 pt

\section{Domination and $2$-factored domination numbers in a graph containing a claw}
In this section, we consider the upper bound of $\gamma_{2f}(G)/\gamma(G)$ when a graph $G$ contains a claw as an induced subgraph. The following construction shows that there is a graph $G$ with the ratio $\gamma_{2f}(G)/\gamma(G)$ violates the bound of $3$ although every vertex of $G$ is in a triangle.
\vskip 5 pt

\begin{figure}[htbp]
\centering
\begin{tikzpicture}[
    main_node/.style={
        circle,
        fill=black,
        inner sep=0pt,
        minimum size=8pt
    }
]

\node[main_node, label=above:$x$] (0) at (0, 0) {};

\node[main_node, label=above:$s_{1}$] (1) at (4, 5) {};
\node[main_node] (2) at (4, -4) {};
\node[main_node, label=below:$w_{1, 1}$] (3) at (2.8, 1.25) {};
\node[main_node] (4) at (1.8, 1.7) {};
\node[main_node] (5) at (1.8, 0.8) {};
\node[main_node, label=below:$w_{1, 2}$] (6) at (2.8, -1) {};
\node[main_node] (7) at (1.8, -0.5) {};
\node[main_node] (8) at (1.8, -1.5) {};

\node[main_node, label=above:$s_{2}$] (9) at (-4, 5) {};
\node[main_node] (10) at (-4, -4) {};
\node[main_node, label=below:$w_{2, 1}$] (11) at (-2.8, 1.25) {};
\node[main_node] (12) at (-1.8, 1.7) {};
\node[main_node] (13) at (-1.8, 0.8) {};
\node[main_node] (14) at (-1.8, -0.5) {};
\node[main_node] (15) at (-1.8, -1.5) {};
\node[main_node, label=below:$w_{2, 1}$] (16) at (-2.8, -1) {};

\path[draw, thick]
(1) edge (0)
(1) edge (3)
(1) edge (6)
(1) edge (2)
(0) edge (2)
(4) edge (3)
(3) edge (5)
(5) edge (4)
(4) edge (0)
(0) edge (5)
(0) edge (7)
(0) edge (8)
(7) edge (8)
(7) edge (6)
(8) edge (6)
(0) edge (9)
(9) edge (10)
(10) edge (0)
(9) edge (11)
(9) edge (16)
(12) edge (0)
(13) edge (0)
(14) edge (0)
(15) edge (0)
(12) edge (13)
(13) edge (11)
(11) edge (12)
(16) edge (14)
(14) edge (15)
(16) edge (15);

\end{tikzpicture}
\vspace{10pt}
\caption{The Graph $F(t, m)$ when $t = 2$ and $m = 2$.}
\label{F}
\end{figure}
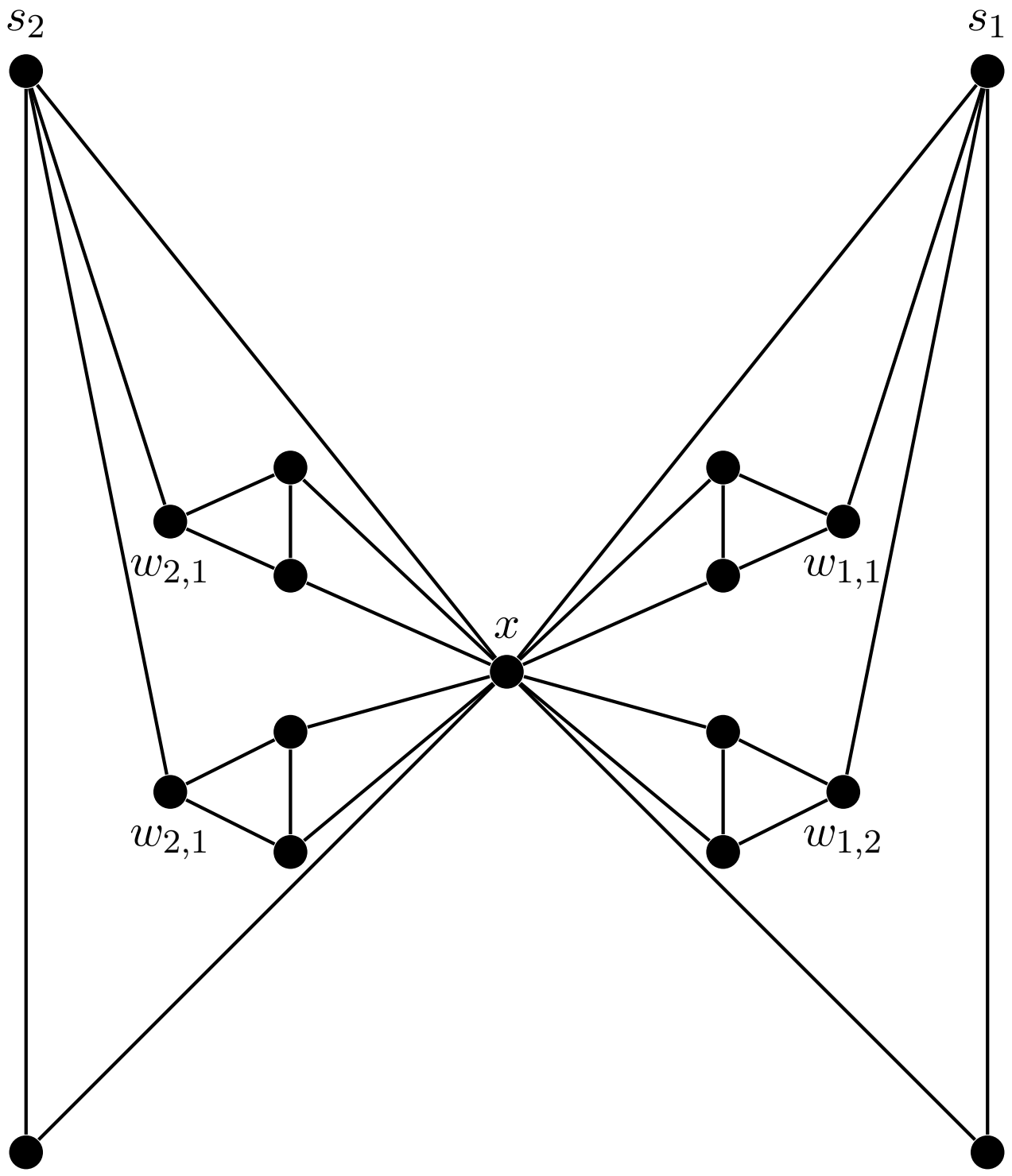

\noindent \textit{The Graphs $F(t, m)$.} Let $t \ge 2$ and $m \ge 1$. We let $xs_jr_jx$ for $1 \le j \le t$ be $t$ copies of a triangle having $x$ in common, further, for each $j$ and each $1 \le i \le m$, we let $w_{j,i}a_{j,i}b_{j,i}w_{j, i}$ be $tm$ vertex disjoint copies of triangles. The graph $F(t, m)$ is constructed by adding the edges $s_jw_{j,i}$, $xa_{j,i}$ and $xb_{j,i}$ for all $1 \le j \le t$ and $1 \le i \le m$. It can be checked that the graph $F(t,m)$ has $1 + t(3m + 2)$ vertices, every vertex is in a triangle, and has a claw centered at $x$. Moreover, $x$ is a cut vertex. An example of the graph $F(t, m)$ when $t = 2$ and $m = 2$ is illustrated in Figure \ref{F}.
\vskip 5 pt

\vskip 5 pt

\begin{prop}\label{prop1}
For $t \ge 2$ and $m \ge 1$, we have $\gamma(F(t,m)) = t+1$ and $\gamma_{2f}(F(t,m)) = 3+3m(t-1)$. In particular, 
\begin{align*}
    \frac{\gamma_{2f}(F(t,m))}{\gamma(F(t,m))} = \frac{3+3m(t-1)}{t + 1} > 3
\end{align*}
when $mt > m + t$.
\end{prop}
\begin{proof}
We first show that $\gamma(F(t,m)) = t+1$. Clearly, $\{x, s_{1}, ..., s_{t}\}$ is a dominating set of $F(t, m)$. By the minimality of $\gamma(F(t, m))$, we have that $\gamma(F(t, m)) \geq t + 1$. Conversely, we let $D$ be a smallest dominating set of $F(t, m)$. We first consider the case when $x \in D$. To dominate $w_{j, 1}$ for all $1 \leq j \leq t$, we have that $|D \cap \{w_{j, 1}, a_{j, 1}, b_{j, 1}, s_{j}\}| \geq 1$. Thus, $\gamma(F(t, m)) = |D| \geq 1 + \sum^{t}_{i = 1}|D \cap \{w_{j, 1}, a_{j, 1}, b_{j, 1}, s_{j}\}| \geq t + 1$. When $x \notin D$, to dominate $\{a_{j, 1}, r_{j}\}$, we have that $|D \cap \{w_{j, 1}, a_{j, 1}, b_{j, 1}, s_{j}, r_{j}\}| \geq 2$ for all $1 \leq j \leq t$. Thus, $\gamma(F(t, m)) = |D| \geq 1 + \sum^{t}_{i = 1}|D \cap \{w_{j, 1}, a_{j, 1}, b_{j, 1}, s_{j}, r_{j}\}| \geq 2t$. In both case, $\gamma(F(t, m)) \geq t + 1$. This implies that $\gamma(F(t, m)) = t + 1$.
\vskip 5 pt

\indent We will show that $\gamma_{2f}(F(t, m)) = 3 + 3m(t - 1)$. We can see that the set of vertices of triangles $xs_{1}r_{1}x$ and $w_{j, i}a_{j, i}b_{j, i}w_{j, i}$ for all $2 \leq j \leq t$ and $1 \leq i \leq m$ is a $2$-factored dominating set of $F(t, m)$. By the minimality of $\gamma_{2f}(F(t, m))$, we have that $\gamma_{2f}(F(t, m)) \leq 3 + 3m(t - 1)$. Conversely, we let $S$ be a smallest $2$-factored dominating set of $F(t, m)$. If $x \notin S$, then $s_{j}, r_{j}$ are not in any cycle of $F(t, m)$. This implies that $r_{j}$ is not adjacent to any vertex of $S$. This contradicts $S$ is a dominating set. Thus, we have that $x \in S$. We can let $C$ be a cycle of $F(t, m)[S]$ containing $x$. Clearly, $V(C) \subseteq \{x, w_{j, i}, a_{j, i}, b_{j, i}, s_{j}, r_{j}\}$ for some $1 \leq j \leq t$ because $x$ is a cut vertex. Without loss of generality, we let $V(C) \subseteq \{x, w_{1, i}, a_{1, i}, b_{1, i}, s_{1}, r_{1}\}$. The only remaining vertex disjoint cycle are $w_{j, i}a_{j, i}b_{j, i}w_{j, i}$. We have that $\cup^{t}_{j = 2}(\cup^{m}_{i = 1}\{w_{j, i}, a_{j, i}, b_{j, i}\}) \subseteq S$ to dominate $\{w_{j, i}, a_{j, i}, b_{j, i}\}$ for all $2 \leq j \leq t$ and $1 \leq i \leq m$. Thus, $\gamma_{2f}(F(t, m)) = |S| \geq 3 + \sum^{m}_{i = 1}(\sum^{t}_{j = 2}|\{w_{j, i}, a_{j, i}, b_{j, i}\}|) \geq 3 + 3m(t - 1)$, implying that $\gamma_{2f}(F(t, m)) = 3 + 3m(t - 1)$.
\end{proof}
\vskip 5 pt

\indent Although, it seems the value of $\frac{\gamma_{2f}(F(t,m))}{\gamma(F(t,m))}$ in Proposition \ref{prop1} can be arbitrary large due to the value $m$ and $t$, this can be checked that it still depends on the maximum degree of the graph. We see that $\Delta(F(t,m)) = 2t(m+1)$. We aim to find a value $C$ such that
\begin{align*}
\frac{\gamma_{2f}(F(t,m))}{\gamma(F(t,m))}
= \frac{3+3m(t-1)}{t+1} \leq C\Delta.
\end{align*}
Let
\begin{align*}
h(t,m) = \frac{3+3m(t-1)}{(t+1)\Delta}.
\end{align*}
Thus, it suffices to show that $h(t,m)\leq C$. Observe that
\begin{align*}
\frac{\partial h(t,m)}{\partial m}
= \frac{3(t-2)}{2t(t+1)(m+1)^2}\geq 0.
\end{align*}
Hence, $h(t,m)$ is nondecreasing with respect to $m$. Moreover,
\begin{align*}
\lim_{m\to\infty}h(t,m)
= \frac{3(t-1)}{2t(t+1)}
\end{align*}
which can be maximized at $t=1+\sqrt{2}$. Since $t$ is a positive integer with $t\geq 2$, the maximum occurs at $t=2$ or $t=3$, both of which give the maximum value of $\frac{3(t-1)}{2t(t+1)}$ at $\frac{1}{4}$. Consequently,
\begin{align*}
h(t,m)\leq\lim_{m\to\infty}h(t,m)\leq\frac{1}{4}.
\end{align*}
Therefore, we obtain
\begin{align*}
\frac{\gamma_{2f}(F(t,m))}{\gamma(F(t,m))}
\leq \frac{\Delta(F(t,m))}{4}.
\end{align*}
\vskip 5 pt


\noindent \textbf{Acknowledgments} Moe Moe Oo has been supported by Petchra Pra Jom Klao Doctoral Scholarship from King Mongkut's University of Technology Thonburi~(11/2567).

\end{document}